\documentclass[12pt,a4paper,reqno]{amsart}
\usepackage{amssymb,latexsym,amsfonts,amsthm,upref,amsmath,capt-of}
\usepackage[english]{babel}
\usepackage[margin=1in]{geometry} 
\usepackage[foot]{amsaddr}
\usepackage[dvipsnames,x11names]{xcolor}
\usepackage{hyperref}   
\hypersetup{colorlinks,citecolor=green,filecolor=black,linkcolor=red,urlcolor=blue}
\usepackage{comment} 
\usepackage{enumerate} 
\usepackage{tikz}
\usetikzlibrary{chains}
\usepackage{float}
\usepackage{cleveref}
\usepackage{mathtools}
\usepackage{cite}
\usepackage{filecontents}
\usepackage{bbm}

\makeatletter

\newcommand{\leqnomode}{\tagsleft@true}
\newcommand{\reqnomode}{\tagsleft@false}

\makeatother

\newcommand{\ta}[1]{\tau_{\lambda_{1},\theta_{1}}}

\newtheorem{thm}{Theorem}
\newtheorem{prop}{Proposition}
\newtheorem{lem}{Lemma}
\numberwithin{equation}{section}
\numberwithin{prop}{section}
\numberwithin{lem}{section}
\numberwithin{thm}{section}

\numberwithin{cor}{section}

\theoremstyle{definition}

\numberwithin{defn}{section}

\usepackage{mathtools}
\usepackage{tikz}
\usetikzlibrary{chains}
\usepackage{graphics}
\usepackage{epic,eepic}

\newtheorem{rem}{Remark}
\numberwithin{rem}{section}

\newcommand{\beq}{\begin{equation}}
\newcommand{\eeq}{\end{equation}}
\newcommand{\beqn}{\begin{equation*}}
\newcommand{\eeqn}{\end{equation*}}

\newcommand{\g}{\mathfrak{g}}
\newcommand{\wtg}{\widetilde{\mathfrak{g}}}
\newcommand{\h}{\mathfrak{h}}
\newcommand{\whh}{\widehat{\mathfrak{h}}}
\newcommand{\wth}{\widetilde{\mathfrak{h}}}

\newcommand{\whq}{\widehat{Q}}
\newcommand{\whn}{\widehat{\nu}}

	\title[]{A note on Feigin-Stoyanovsky's type subspaces of level one  standard modules for $D_{l+1}^{(2)}$}

\author{M. Butorac}
\address{Marijana Butorac:\newline\indent
	Faculty of Mathematics, University of Rijeka,\newline\indent Radmile Matej\v{c}i\'{c} 2, 51000 Rijeka, Croatia}
\email{mbutorac@math.uniri.hr}



\begin{document}

\begin{abstract}
	We consider Feigin-Stoyanovsky's type subspaces associated with integrable
	highest weight modules of level one for twisted affine Lie algebras of type $D_{l+1}^{(2)}$. By using the theory of vertex operator algebras we construct combinatorial bases of Feigin-Stoyanovsky's type subspaces given in terms of difference and initial conditions.
\end{abstract}

\maketitle



\numberwithin{equation}{section}

\section*{Introduction}
Principal subspaces of affine integrable highest weight modules were introduced by B. L. Feigin and A. V. Stoyanovsky in \cite{FS}. In the case of standard modules for affine Kac-Moody algebra $\widetilde{sl}_2$ principal subspaces coincide with Feigin-Stoyanovsky's type subspaces, introduced by M. Primc in \cite{P94}. Combinatorial bases of Feigin-Stoyanovsky's type subspaces of standard $A^{(1)}_{l}$-modules (see \cite{P94}, \cite{J1}, \cite{T10}, \cite{T101}, \cite{J2}, \cite{JP}) are related to $(k, l + 1)$-admissible configurations studied in \cite{FJLMM,FJMMT1}. In works \cite{L} and \cite{LM}, H. Li and A. Milas used these bases in the study of Feigin-Stoyanovsky's type subspaces of level one standard $A^{(1)}_{l}$-modules from jet-algebra view point.

The construction of combinatorial bases of Feigin-Stoyanovsky's type subspaces from \cite{P94} was further extended to standard modules of untwisted affine Lie algebras (see \cite{P00}, \cite{B},  \cite{T11},  \cite{P13}, \cite{BPT}, \cite{T18}). More recently, in \cite{PT}, \cite{PT1}, M. Primc and G. Trup\v cevi\' c connected combinatorial bases of Feigin–Stoyanov\-sky's type subspace of level $k \geq 1$ standard module $L(k\Lambda_0)$ for affine Lie algebras $C_{2l}^{(1)}$ with combinatorial bases of standard $C_{l}^{(1)}$-module $L(k\Lambda_0)$ studied in \cite{PŠ}.

In this note we consider Feigin-Stoyanovsky's type subspaces associated with integrable highest weight modules of level one for twisted affine Lie algebras of type $D_{l+1}^{(2)}$. By using relations among twisted vertex operators which act on standard modules, we find  spanning sets of Feigin-Stoyanovsky's type subspaces. Following the approach from \cite{P00} and \cite{B} for the case of affine Lie algebra of type $D_{l+1}^{(1)}$, elements of the spanning sets are described by using certain initial and difference conditions. Coefficients of intertwining operators among twisted modules (see \cite{DLM}, \cite{Li}, \cite{DL96}, \cite{X95}) coming from the lattice construction of level one standard $D_{l+1}^{(2)}$-modules, enabled us to prove linear independence of the spanning sets simultaneously for level one standard modules.

\section{Feigin-Stoyanovsky's type subspaces}
\subsection{Vertex operator construction of level one standard modules}\label{imp}
Let $\g$ be a complex simple Lie algebra of type  $D_{l+1}$, for $l \geq 2$, with the Cartan subalgebra $\h$, the root system $R$, root lattice $Q$, weight lattice $P$ and with the standard nondegenerate symmetric invariant bilinear form $\langle \cdot, \cdot \rangle$. Using this form one can identify $\h$ and $\h^{\ast}$ via $\langle  \alpha, h \rangle=\alpha(h)$ for $\alpha \in \h^{\ast}$ and $h \in \h$. Let  $ \alpha_i=v_i-v_{i+1}$ for $1 \leq i \leq l$, $\alpha_{l+1}=v_l+v_{l+1}$ be simple roots where $\{v_i\}$ is a standard basis of $\mathbb{R}^{l+1}$ and let $\g=\mathfrak{n}_{-} \oplus \mathfrak{h} \oplus \mathfrak{n}_{+}$ be the corresponding triangular decomposition. Let $\theta=v_1+v_2$ be the highest root and 
\beqn
\lambda_i=v_1+\ldots +v_i, \ \text{for} \  1 \leq i \leq l-1,
\eeqn
\beqn
\lambda_l=\frac{1}{2}(v_1+\ldots +v_l-v_{l+1}), 
\eeqn
\beqn
\lambda_{l+1}=\frac{1}{2}(v_1+\ldots +v_l+v_{l+1}), 
\eeqn
the fundamental weights.

Fix a minuscule weight $\lambda_1=v_1$, and the set of colors
\beqn
\Gamma_1=\left\{ \alpha \in R : \left<\alpha, \lambda_1\right>=1\right\}=\left\{v_1\pm v_i: 2\leq i \leq l+1\right\},
\eeqn
(cf. \cite{P00}, \cite{P94}, \cite{B}). Following \cite{P00}, we will use the following notations for the colors 
\beqn
1\underline{i}=v_1- v_i, \ \ 1i=v_1+ v_i,
\eeqn  
and $x_{1\underline{i}}$ and $x_{1i}$ for the corresponding root vectors. We have a $\mathbb{Z}$-gradation of $\g$
\beqn
\g=\g_{-1} \oplus \g_0 \oplus \g_1,
\eeqn
where
\beqn
\g_0=\h \oplus \left(\oplus_{\left<\alpha, \lambda_1\right>=0} \mathbb{C}x_{\alpha}\right), \ \ \text{and} \ \  \g_{\pm 1}=\oplus_{\alpha \in \pm \Gamma_1} \mathbb{C}x_{\alpha}.
\eeqn
The subspaces $\g_{\pm 1} \subset \g$ are commutative subalgebras of $\g$, $\g_0$ is reductive with the center of $\g_0$ equal to $\mathbb{C}\lambda_1^{\vee}$. Lie algebra $[\g_0, \g_0]$ is a simple Lie algebra of type $D_{l}$ for $l\geq 3$, 
and semi-simple Lie algebra of type $ A_1 \oplus A_1$ for $l=2$, with root basis $\left\{\alpha_2, \ldots , \alpha_{l+1}\right\}$, (cf. \cite{B}, \cite{P94}, \cite{P00}).

Let $\nu$ be the Dynkin diagram automorphism $\nu$ of order 2, see Figure \ref{figure}, which we extend linearly to an automorphism of Cartan subalgebra $\mathfrak{h}=\mathbb{C}\otimes_{\mathbb{Z}}Q$.

\tikzset{node distance=2em, ch/.style={circle,draw,on chain,inner sep=2pt},chj/.style={ch,join},every path/.style={shorten >=4pt,shorten <=4pt},line width=1pt,baseline=-1ex}

\newcommand{\alabel}[1]{%
{\tiny \(\mathrlap{#1}\)}
}

\newcommand{\mlabel}[1]{%
  \(#1\)
}

\let\dlabel=\alabel
\let\ulabel=\mlabel

\newcommand{\dnode}[2][chj]{%
\node[#1,label={below:\dlabel{#2}}] {};
}

\newcommand{\dnodea}[3][chj]{%
\dnode[#1,label={above:\ulabel{#2}}]{#3}
}

\newcommand{\dnodear}[1]{%
\dnode[chj,label={above right:\dlabel{#1}}] {}
}

\newcommand{\dnodeanj}[2]{%
\dnodea[ch]{#1}{#2}
}

\newcommand{\dnodenj}[1]{%
\dnode[ch]{#1}
}

\newcommand{\dnodebr}[1]{%
\node[chj,label={below right:\dlabel{#1}}] {};
}

\newcommand{\dnoder}[2][chj]{%
\node[#1,label={right:\dlabel{#2}}] {};
}

\newcommand{\dydots}{%
\node[chj,draw=none,inner sep=1pt] {\dots};
}

\newcommand{\QRightarrow}{%
\begingroup
\tikzset{every path/.style={}}%
\tikz \draw (0,3pt) -- ++(1em,0) (0,1pt) -- ++(1em+1pt,0) (0,-1pt) -- ++(1em+1pt,0) (0,-3pt) -- ++(1em,0) (1em-1pt,5pt) to[out=-75,in=135] (1em+2pt,0) to[out=-135,in=75] (1em-1pt,-5pt);
\endgroup
}

\newcommand{\QLeftarrow}{%
\begingroup
\tikz
\draw[shorten >=0pt,shorten <=0pt] (0,3pt) -- ++(-1em,0) (0,1pt) -- ++(-1em-1pt,0) (0,-1pt) -- ++(-1em-1pt,0) (0,-3pt) -- ++(-1em,0) (-1em+1pt,5pt) to[out=-105,in=45] (-1em-2pt,0) to[out=-45,in=105] (-1em+1pt,-5pt);
\endgroup
}
\begin{align*}
&D_{l+1} &&\hspace{-15pt}
\begin{tikzpicture}
\begin{scope}[start chain]
\dnode{1}
\dnode{2}
\node[chj,draw=none] {\dots};
\dnode{l-1}
\dnode{l}
\end{scope}
\begin{scope}[start chain=br going above]
\chainin(chain-4);
\dnodear{l+1}
 \draw[latex-latex,shorten >=2mm,shorten <=2mm] (3.7,1)  to[bend left]     (chain-5);
 \end{scope}
\end{tikzpicture}
\end{align*}
\begingroup\vspace*{-\baselineskip}

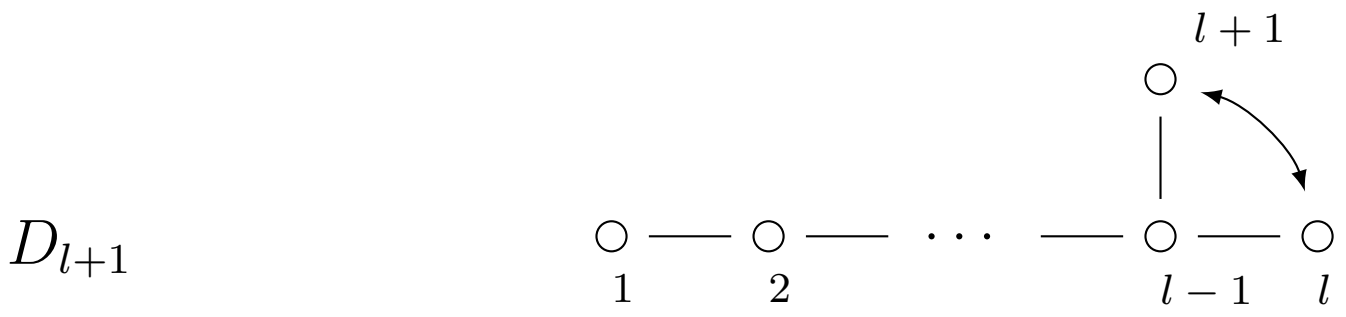
\captionof{figure}{Finite Dynkin diagram and the automorphism $\nu$}\label{figure}
\vspace*{\baselineskip}\endgroup
Set
\beqn
\mathfrak{h}_{(m)}=\left\{x \in \mathfrak{h}:\nu(x)=(-1)^mx\right\},
\eeqn
for $m \in \mathbb{Z}$, so that we have
\beqn
\mathfrak{h}=\mathfrak{h}_{(0)} \oplus \mathfrak{h}_{(1)}, \ \ \ \text{where} \ \ \ \mathfrak{h}_{(0)}=\bigoplus_{i=1}^l(\alpha_i +\nu \alpha_i), \ \  \mathfrak{h}_{(1)}=\bigoplus_{i=1}^l(\alpha_i -\nu \alpha_i). 
\eeqn
Let $\pi_{m}: \mathfrak{h} \rightarrow \mathfrak{h}_{(m)}$ denotes the projection  onto $\mathfrak{h}_{(m)}$ and let $\alpha_{(m)}=\pi_{m}(\alpha)$ for $\alpha \in \mathfrak{h}$.

We recall the construction of the level one standard modules of twisted affine Lie algebra of type $D_{l+1}^{(2)}$ from \cite{L85} (see also \cite{BK},  \cite{CalLM14}, \cite{DL96}, \cite{FLM1}, \cite{FLM2}). Consider the twisted affine Lie algebra
\beqn
\wth[\nu] = \coprod_{m \in \mathbb{Z}} \h_{(m)} \otimes t^{m/2} \oplus \mathbb{C}c\oplus \mathbb{C}d= \h_{(0)} \otimes  \mathbb{C}[t,t^{-1}] \oplus \h_{(1)} \otimes t^{1/2} \mathbb{C}[t,t^{-1}] \oplus \mathbb{C}c\oplus \mathbb{C}d,
\eeqn 
its Heisenberg subalgebra
\beqn
\whh[\nu] _{\frac{1}{2}\mathbb{Z}}= \whh[\nu] ^{+} \oplus \whh[\nu] ^{-}\oplus \mathbb{C}c  
\eeqn   
where
\beqn
\whh[\nu] ^{\pm}= \mathfrak{h}_{(0)} \otimes  t^{\pm 1}\mathbb{C}[t^{\pm 1}] \oplus \h_{(1)} \otimes t^{\pm 1/2}\mathbb{C}[t^{\pm 1}],
\eeqn 
and irreducible $\whh[\nu] _{\frac{1}{2}\mathbb{Z}}$-module
\beqn
S[\nu]=U  ( \wth[\nu]  )\otimes_{U_+}\mathbb{C}\cong S (\whh[\nu] ^{-} ), \quad\text{where}\quad
U_+=U(\textstyle\prod_{m\in\frac{1}{2}\mathbb{Z}_{\geq 0}}\mathfrak{h}_{(2m)}\otimes t^m\oplus \mathbb{C}c\oplus \mathbb{C}d).
\eeqn
The space $S[\nu]$ is linearly isomorphic to the symmetric algebra $S (\whh[\nu] ^{-} )$.

Denote by $\whq$ the central extension of the root lattice $Q$ by the cyclic group $\langle -1\rangle$, \beq\label{ce1}
1\longrightarrow\left<-1\right>\longrightarrow\whq\overset{\overline{~~}}{\longrightarrow} Q\longrightarrow 1
\eeq
with the associated commutator map $C_0:Q \times Q \rightarrow \mathbb{C}^{\times}$, so that 
$aba^{-1}b^{-1}=C_0(\overline{a},\overline{b})$, where $ C_0(\overline{a},\overline{b})=(-1)^{\langle \overline{a},\overline{b} \rangle}$ for $a,b \in \whq$.

Define  
\begin{equation*}
	U_{T}=\mathbb{C}[\whq ]\otimes_{\mathbb{C}[\widehat{N}]}T\cong \mathbb{C}[Q/N],\end{equation*}
the induced $\whq $-module, where   $\widehat{N}$ is the subgroup of $\whq $ obtained by pulling back $N=\h_{(1)}\cap Q$, and $T$ denotes the one dimensional $\widehat{N}$-module $\mathbb{C}$ with character $\tau: \widehat{N} \rightarrow \mathbb{C}^{\times}$. $U_T$ is an $\wth[\nu]$-module with
\beqn \label{opd}
d \cdot a=- \textstyle \frac{1}{2}\langle \overline{a}+\nu \overline{a},\overline{a}\rangle a,
\eeqn (cf. \cite{L85,CalLM14}) and we have an isomorphism $U_T \cong \mathbb{C}[\pi_0 Q] \otimes T$ of $\wth[\nu]$-modules.

Denote by $\whn$  the lifting of $\nu$ to the involutive automorphism of $\whq$, such that  
\beqn
\overline{\whn a}=\nu \overline{a}  \quad \text{for all}\quad  a \in \whq\qquad\text{and} \qquad  \whn a=a \quad \text{ if }  \quad  \nu\overline{a}=\overline{a}.
\end{equation*}
We will use the same symbol $\whn:=\nu \otimes \whn$ to denote the extension of the automorphism $\whn$ to the lattice vertex operator algebra $V_Q$, such that $\whn^2=1$ (cf. \cite{BK, L85}). For any positive integer $k$ we write $\whn=\whn^{\otimes k}$ for the extension of $\whn$ to the vertex operator algebra $V_Q^{\otimes k}$. Then the space 
\begin{equation*}
V_{Q}^{T}=S[\nu]\otimes U_T,\end{equation*}
has a structure of the irreducible $\whn$-twisted module for $V_Q$.

Choose a section $e:Q \rightarrow \whq$ normalized by the condition $e_0=1$ and $\overline{e_{\alpha}}=\alpha$ for all $\alpha \in Q$   and  
$$
e_{\alpha}e_{\beta}=\epsilon_{C_0}(\alpha,\beta)e_{\alpha+\beta}~ \text{ for all }~\alpha,\beta\in Q,
$$
where $\epsilon_{C_0}$ is a 2-cocycle 
\beqn
\epsilon_{C_0}(\alpha_i,\alpha_j) = \left\{ \begin{array}{cc} 1 & \ \text{for} \  i\leq j\\ (-1)^{\langle \alpha_i, \alpha_j\rangle} & \ \text{for} \  i \geq j. \end{array}\right.
\eeqn

For each $e_{\alpha}\in\whq$, we consider $\whn$-twisted vertex operator
\beq \label{vo1}
Y^{\whn}(\iota(e_{\alpha}),z)=2^{-\frac{\left<\alpha,\alpha\right>}{2}}E^{-}(-\alpha,z)E^{+}(-\alpha,z)e_{\alpha}z^{\alpha_{(0)}+\frac{\left<\alpha_{(0)},\alpha_{(0)}\right>}{2}-\frac{\left<\alpha,\alpha\right>}{2}},\eeq
where
\beqn
E^{\pm}(-\alpha,z)=\text{exp}\left(\sum_{m\in\pm\frac{1}{2}\mathbb{Z}_{+}}\frac{-\alpha_{(2m)}(m)}{m}z^{-m}\right),
\eeqn
with commutator relation
\beq \label{vo2}
E^{+}(\alpha,z_1)E^{-}(\beta,z_2)=\prod_{p=0}^1\left(1-(-1)^p\frac{z_2^{1/2}}{z_1^{1/2}}\right)^{\langle \nu ^p\alpha, \beta\rangle}E^{-}(\beta,z_2)E^{+}(\alpha,z_1).
\eeq
The component operators $x_{\alpha}^{\whn}(m)$ defined by 
\beqn
Y^{\whn}(\iota(e_{\alpha}),z)=\sum_{m\in\frac{1}{2}\mathbb{Z}}x_{\alpha}^{\whn}(m)z^{-m-\frac{\left<\alpha,\alpha\right>}{2}},
\eeqn
satisfy 
\beq\label{vo3_1}
x_{\nu\alpha}^{\whn}(m)= (-1)^{2m}x_{\alpha}^{\whn}(m) \quad\text{for all}\quad m \in\textstyle \frac{1}{2}\mathbb{Z},
\eeq
(see \cite{L85}, \cite{CalLM14}). We also have
\beq\label{vo3}
x_{\alpha}^{\whn}(m)e_{\beta}= C \cdot e_{\beta}x_{\alpha}^{\whn}(m+\langle \alpha_{(0)}, \beta \rangle) \quad\text{for all}\quad \alpha, \beta \in Q.
\eeq

Fix an element $\gamma=\pi_0 \lambda_l$ from $\h_{(0)}$. Note that $\left< \gamma , \alpha \right> \in \frac{1}{2}\mathbb{Z}$  for all $\alpha \in Q$.
Following \cite{L85} and \cite{CalLM14}, we define a $\gamma$-shifted $\whn$-twisted vertex operator $Y^{\whn, \gamma}(\iota(e_{\alpha}),z)$ on $V_Q^{T}$ by
\beqn
Y^{\whn, \gamma}(\iota(e_{\alpha}),z)=
Y^{\whn}(\iota(e_{\alpha}),z)z^{\left<\alpha_{(0)}, \gamma\right>}
= 2^{-\frac{\left<\alpha,\alpha\right>}{2}}E^{-}(-\alpha,z)E^{+}(-\alpha,z)e_{\alpha}z^{\alpha_{(0)}^{\gamma}+\frac{\left<\alpha_{(0)},\alpha_{(0)}\right>}{2}-\frac{\left<\alpha,\alpha\right>}{2}},
\eeqn
where the operators $z^{\alpha_{(0)}^{\gamma}}$ act by
\beqn
z^{\alpha_{(0)}^{\gamma}} b\otimes t=z^{\left<\alpha_{(0)}, \gamma+\overline{b}\right>}b\otimes t,
\eeqn
for $b \in \widehat{Q}$, $t \in T$. 
The component operators $x_{\alpha}^{\whn, \gamma}(m)$, $m \in \frac{1}{2}\mathbb{Z}$, given by  
\beqn 
Y^{\whn, \gamma}(\iota(e_{\alpha}),z)=\sum_{m\in\frac{1}{2}\mathbb{Z}}x_{\alpha}^{\whn, \gamma}(m)z^{-m-1}=x_{\alpha}^{\whn, \gamma}(z),
\eeqn
satisfy
\beq\label{svo}
x_{\alpha}^{\whn, \gamma}(m) =x_{\alpha}^{\whn}(m+\left<\alpha_{(0)}, \gamma\right>).
\eeq
From \cite[Prop. 5.4]{Li}, follows that $(V_Q^{T, \gamma}=V_Q^{T}, Y^{\whn, \gamma})$ is a $ \nu_{\gamma}\whn$-twisted $V_Q$-module, where 
$\nu_{\gamma}=e^{-2\pi \sqrt{-1}\gamma (0)}$
is an automorphism of $V_Q$.

Denote by $\whn$ the lifting of $\nu$ to an automorphism of $\g$ given with
\beqn
\whn x_{ \alpha}= x_{ \nu \alpha}. 
\eeqn
For $m\in\mathbb{Z}$ set the $(-1)^m$-eigenspace of $\whn$ in $\g$
\beqn
\g_{(m)}=\{x\in\g\  | \ \whn(x)=(-1)^m x\},
\eeqn
and let $\pi_{m}$ be projections of $\g$ onto $\g_{(m)}$. We will write $ {\mathfrak{g}_{0}}_{(m)}= \pi_m(\mathfrak{g}_0)$ and ${\g_{\pm 1}}_{(m)}=\pi_m(\g_{\pm 1})$. Note that we have 
\beqn
{\g_{\pm 1}}_{(0)}=\oplus_{i=2}^{l-1} \mathbb{C}x_{\pm1i}\oplus_{i=2}^{l-1} \mathbb{C}x_{\pm1\underline{i}}\oplus \mathbb{C}(x_{\pm1\underline{l+1}}+x_{\pm1l+1}),  \ {\g_{\pm 1}}_{(1)}= \mathbb{C}(x_{\pm1\underline{l+1}}-x_{\pm1l+1}).
\eeqn

Form the $\whn$-twisted affine Lie algebra $\wtg[\whn]$ associated to $\g$ and $\whn$:
\beqn 
\wtg[\whn]=\coprod_{m\in\frac{1}{2}\mathbb{Z}}\mathfrak{g}_{(2m)}\otimes t^{m} \oplus\mathbb{C}c\oplus\mathbb{C}d.\eeqn
Set $x(m)=x \otimes t^m$ for $x\in\mathfrak{g}_{(2m)}$ and $m\in\frac{1}{2}\mathbb{Z}$, then commutation relations in $\wtg[\whn]$ are
\beqn
[x(m),y(n)]=[x,y](m+n)+\left<x,y\right>m\delta_{m+n,0}c,
\ [c,\wtg[ \whn]]=0,  \ [d,x(m)]=m x(m).
\eeqn
The Lie algebra $\wtg[\whn]$ is isomorphic to $D_{l+1}^{(2)}$ (cf. \cite{K}).

Let $\whn_{\gamma}$ be the automorphism of Lie algebra  $\g$ such that
$$
\whn_{\gamma} h  = \nu h  \quad\text{for all} \quad h \in \h  
\qquad\text{and}\qquad
\whn_{\gamma} x_{\alpha}  = (-1)^{2\left<\alpha, \gamma\right>}\whn x_{\alpha}  \quad\text{for all} \quad\alpha \in Q.
$$ 
Then  $\whn_{\gamma}^2=1$  and the $\whn_{\gamma}$-twisted affine Lie algebra 
$\wtg[\whn_{\gamma}]$
associated to $\g$   coincides with $\wtg[\whn]$.

The representations of $\wth[\nu]$ on $V_Q^T$ uniquely extend to the representations of $\wtg[\whn]$ by
\begin{equation*}
	(x_{\alpha})_{(2m)}\otimes t^m\mapsto  x^{\whn,\gamma}_{\alpha}(m)\quad\text{for all}\quad  m\in\textstyle\frac{1}{2}\mathbb{Z},\,\alpha\in Q, 
\end{equation*}
(see \cite[Thm. 10.1]{L85} and \cite[Thm. 4.2]{CalLM14}). More precisely, 
$$V_Q^T \cong L(\Lambda_0), \ \ \ V_Q^{T,\gamma}\cong L(\Lambda_l),$$
with highest weight vectors $v_{  \Lambda_0 }=1  \otimes 1$ and $v_{ \Lambda_l}$ respectively. To  make it easier to follow the text, in the rest of the paper we will denote the coefficients of the vertex operators with $x^{\whn}_{\alpha}(m)$, and from the context will be clear are these coefficients shifted or not.

\subsection{Definition of Feigin-Stoyanovsky's type subspaces}

Let $\Lambda_0, \ldots, \Lambda_l$ be the fundamental weights of $\wtg[\whn]$ and let  $L(\Lambda)$ be an integrable highest weight $\wtg[\whn]$-module with a highest weight
$$\Lambda=k_0\Lambda_0 +k_1\Lambda_1+ \cdots +k_{l-1}\Lambda_{l-1}+ k_l\Lambda_l,$$
$k_i \in \mathbb{Z}_{+}$ for $i=0, \ldots, l$, highest weight vector $v_{\Lambda}$ and of level 
$$k=k_0+2k_1 + \cdots +2k_{l-1}+k_l.$$

With respect to $\lambda_1$ we have an induced $\mathbb{Z}$-gradation 
\beqn
\wtg[\whn]={\mathfrak{g}_{-1}}[\whn] \oplus {\mathfrak{g}_{0}[\whn]} \oplus {\mathfrak{g}_{1}[\whn]},
\eeqn
of affine Lie algebra $\wtg[\whn]$, where 
\beqn
{\mathfrak{g}_{0}[\whn]}={\mathfrak{g}_{0}}_{(0)} \otimes \mathbb{C}[t,t^{-1}]\oplus {\mathfrak{g}_{0}}_{(1)} \otimes t^{\frac{1}{2}}\mathbb{C}[t,t^{-1}],
\eeqn
and 
\beqn
{\mathfrak{g}_{\pm 1}[\whn]}={\mathfrak{g}_{\pm 1}}_{(0)} \otimes \mathbb{C}[t,t^{-1}]\oplus {\mathfrak{g}_{\pm 1}}_{(1)} \otimes t^{\frac{1}{2}}\mathbb{C}[t,t^{-1}].
\eeqn
The subspaces ${\mathfrak{g}_{\pm 1}[\whn]}$ are commutative subalgebras of $\wtg[\whn]$ and  ${\mathfrak{g}_{0}[\whn]}$-modules.

For each dominant weight $\Lambda$ we define a Feigin-Stoyanovsky's type subspace as
\beq \label{fss}
W_{FS}(\Lambda)=U(\mathfrak{g}_{1}[\whn])v_{\Lambda}.
\eeq

From the discussion from above follows that a Poincar\' e-Birkhoff-Witt spanning set of Feigin-Stoyanovsky's type subspace $W_{FS}(\Lambda)$ can be written as
\beqn
\left\{x^{\whn}(\pi)v_{\Lambda}=x^{\whn}_{\delta_1}(-m_1)x^{\whn}_{\delta_2}(-m_2)\cdots x^{\whn}_{\delta_t}(-m_t)v_{\Lambda}:t \in \mathbb{Z}_{+}, \delta_i \in\pi_{0}(\Gamma_1)\cup \pi_{1}(\Gamma_1), m_i \in \frac{1}{2}\mathbb{Z}\right\}.
\eeqn
Elements from the spanning set can be identified with the monomials from $U(\mathfrak{g}_{1}[\whn])\cong S(\mathfrak{g}_{1}[\whn])$, and following \cite{P00} we refer to elements of the form  $x^{\whn}_{\gamma}(-m)$, $\gamma \in \Gamma_1, m \in \frac{1}{2}\mathbb{Z}$ as factors of monomial $x(\pi)$.

To write relations among monomials in the Poincar\' e-Birkhoff-Witt spanning set we introduce the following notation for twisted vertex operators $x^{\whn}_{\alpha_1+\cdots +\alpha_{l-1}+\alpha_{i}}(z)$, where $i=l$ or $i=l+1$ as
\beqn
x^{\whn}_{\alpha_1+\cdots +\alpha_{l-1}+\alpha_{i}}(z)=x^{\whn}_{10}(z)+x^{\whn}_{1\underline{0}}(z),
\eeqn 
where $x^{\whn}_{10}(z)$ denotes $x^{\whn}_{10}(z)=\sum_{m\in \mathbb{Z}}x^{\whn}_{\alpha_1+\cdots +\alpha_{l-1}+\alpha_{i}}(m)z^{-m-1}$, and $x^{\whn}_{1\underline{0}}(z)$ denotes $x^{\whn}_{1\underline{0}}(z)=\sum_{m\in \frac{1}{2}+\mathbb{Z}}x^{\whn}_{\alpha_1+\cdots +\alpha_{l-1}+\alpha_{i}}(m)z^{-m-1}$.

\section{Bases of Feigin-Stoyanovsky's type subspaces of level one standard modules}
Following \cite{P00} and \cite{B} we introduce a linear order on monomials in the following way. On the set of colors $\Gamma_1$ we define a linear order $<$ by: 
\beqn
1\underline{2} < 1\underline{3}< \ldots < 1\underline{l} < 10=1\underline{0} < 1l < \ldots < 13 < 12.
\eeqn 
On the set of variables $\left\{x^{\whn}_{\delta} (m) : \delta \in \pi_{0}(\Gamma_1)\cup \pi_{1}(\Gamma_1), m\in \frac{1}{2}\mathbb{Z}\right\}$ we define a linear order $<$ by 
\beqn
x^{\whn}_{\delta}(m) < x^{\whn}_{\delta'} (m')\ \ \text{if} \ \  m < m' \ \ \text{or} \ \ m = m', \  \delta \leq \delta'. 
\eeqn 
If we assume that factors in monomials are sorted descendingly from right to left, on the set of monomials we define $<$ as a lexicographic order, where we compare factors from right to left. This order is compatible with multiplication, that is, for monomials $x^{\whn}(\pi), x^{\whn}(\pi'), x^{\whn}(\pi_1 ), x^{\whn}(\pi_2)  \in  S(\mathfrak{g}_1[\whn])$ we have:
\beqn
\text{if} \ \   x^{\whn}(\pi) < x^{\whn}(\pi') \ \ \text{and} \ \ x^{\whn}(\pi_1) < x^{\whn}(\pi_2), \ \ \text{then} \ \  x^{\whn}(\pi)x^{\whn}(\pi_1 ) < x^{\whn}(\pi')x^{\whn}(\pi_2),
\eeqn
(cf. \cite{P00} and \cite{B}).

\subsection{Difference conditions for $W_{FS}(\Lambda)$}
By using vertex operator formula \ref{vo1} and \ref{vo2}, we obtain relations among twisted vertex operators on level one standard modules given in the following Lemma \ref{l1}, which are generalization of relations obtained in \cite{P00}, \cite{B} and \cite{PS18}.
\begin{lem}\label{l1}
	Let $1i, 1j \in \pi_0(\Gamma)$. 
	On $L(\Lambda)$ the following relations hold
	\begin{enumerate}
		\item[a)] $x_{1i}^{\whn}(z)x_{1j}^{\whn}(z)=0$, for $i\neq \underline{0}$, $j \neq 0, \underline{0}, \underline{i}$,
		\item[b)]  $x_{1i}^{\whn}(z)x_{1\underline{0}}^{\whn}(z)=0$, for $i\neq \underline{0}$, 	\item[c)] $x_{1\underline{i}}^{\whn}(z)x_{1i}^{\whn}(z)=Cx_{1\underline{j}}^{\whn}(z) x_{1j}^{\whn}(z)$, for $i,j \neq 0$,
		\item[d)] $x_{1\underline{i}}^{\whn}(z)x_{1i}^{\whn}(z)
		=C x_{10}^{\whn}(z)x_{10}^{\whn}(z)$, for $i \neq \underline{0}$,
		\item[e)] $x_{1\underline{i}}^{\whn}(z)x_{1i}^{\whn}(z)	=Cx_{1\underline{0}}^{\whn}(z)x_{1\underline{0}}^{\whn}(z)$, 
		\item[f)] $x_{1i}^{\whn}(z)x_{1j}^{\whn}(z)x_{1t}^{\whn}(z)=0$, for $i,j,t =2, \ldots, l, 0, \underline{2}, \ldots, \underline{l}$, $C \in \mathbb{C}\setminus \{0\}$.
	\end{enumerate}
\end{lem}

For each power of $z$ from relations among twisted vertex operators from Lemma \ref{l1} we obtain relations between monomials from $S(\mathfrak{g}_1[\whn])$ and we find the leading terms of relations, that is the smallest monomials in these relations. For example, from the relation b) in Lemma \ref{l1}
\beqn
0=x_{1i}^{\whn}(z)x_{1\underline{0}}^{\whn}(z)=\sum_{m \in \frac{1}{2}+\mathbb{Z}}\left(\sum_{p \in \frac{1}{2}+\mathbb{Z}}x_{1i}^{\whn}(-m+p)x_{1\underline{0}}^{\whn}(-p)\right)z^{-m-2},
\eeqn 
follows that the leading term is $x_{1i}^{\whn}(-n-\frac{1}{2})x_{1\underline{0}}^{\whn}(-n)$ for $n \in \frac{1}{2}+\mathbb{Z}$. From relation d)
\begin{eqnarray}\nonumber
	0&=& x_{1\underline{i}}^{\whn}(z)x_{1i}^{\whn}(z)-C x_{10}^{\whn}(z)x_{10}^{\whn}(z)\\
		\nonumber
	&=& \sum_{m \in \mathbb{Z}}\left(\sum_{p \in \mathbb{Z}}\left(x_{1\underline{i}}^{\whn}(-m+p)x_{1i}^{\whn}(-p)-Cx_{10}^{\whn}(-m+p)x_{10}^{\whn}(-p)\right) \right)z^{-m-2}\end{eqnarray} 
and relation e) 
\begin{eqnarray}\nonumber
	0&=& x_{1\underline{i}}^{\whn}(z)x_{1i}^{\whn}(z)-Cx_{1\underline{0}}^{\whn}(z)x_{1\underline{0}}^{\whn}(z)\\
	\nonumber
	&=& \sum_{m \in \mathbb{Z}}\left(\sum_{p \in \mathbb{Z}}\left(x_{1\underline{i}}^{\whn}(-m+p)x_{1i}^{\whn}(-p)\right)-C\sum_{\substack{p_1,p_2 \in \frac{1}{2}+\mathbb{Z}\\ p_1+p_2=m}}x_{1\underline{0}}^{\whn}(-p_1)x_{1\underline{0}}^{\whn}(-p_2)\right)z^{-m-2},
\end{eqnarray}
follows that the leading term is of the form $x_{1\underline{0}}^{\whn}(-\frac{m}{2})x_{1\underline{0}}^{\whn}(-\frac{m}{2})$ for an odd integer $m$ and $x_{10}^{\whn}(-\frac{m}{2})x_{10}^{\whn}(-\frac{m}{2})$ for an even integer $m$. From relation c) follows that the leading term is of the form $x_{1\underline{i}}^{\whn}(-n)x_{1i}^{\whn}(-n)$ for $i < j$ and $m$ even integer and of the form $x_{1i}^{\whn}(-n-1)x_{1\underline{i}}^{\whn}(-n)$ for $i < j$ and $m$ odd integer (see also (9.7) and (9.8) in \cite{B}). 
From relation a) follows that leading terms are of the form $x_{1i}^{\whn}(-n)x_{1j}^{\whn}(-n)$ for $i \neq j$ and $m$ even integer and $x_{1i}^{\whn}(-n-1)x_{1j}^{\whn}(-n)$ for $m$ odd integer and $i>j$ (see also (9.5) and (9.6) in \cite{B}).

We exclude leading terms from the Poincar\' e-Birkhoff-Witt spanning set by expressing them as a sum of higher terms, that is, monomials $x_{1i}^{\whn}(-m)x_{1j}^{\whn}(-m')$, which satisfy difference conditions for $W_{FS}(\Lambda)$. We can express these monomials as linear combination of monomials of the form $x_{1i}^{\whn}(-m)x_{1j}^{\whn}(-m')$, where $m,m' \in \frac{1}{2}\mathbb{Z}$ satisfy one of the following conditions:
\begin{eqnarray}\nonumber
	-m &\leq & -m'-2, \\ \label{ur}
	-m &= & -m'-\frac{3}{2}, \ \text{if} \ i \neq  j=\underline{0},\\ \nonumber
	-m &= & -m'-1, \ \text{if} \ i=j=0,\ \text{or} \ i=j=\underline{0}, \ \text{or} \  1i < 1j.
\end{eqnarray}

\subsection{Initial conditions for $W_{FS}(\Lambda)$}

From the definition of shifted vertex operators follows that
\beq\label{i1}
x^{\whn}_{1\underline{0}}\left(-\frac{1}{2}\right)v_{\Lambda_l}=0,
\eeq
\beq\label{i2}
x^{\whn}_{1i}(-1)v_{\Lambda_l}=0
\eeq
for $i=2, \ldots, l$,
\beq\label{i01}
x^{\whn}_{1j}\left(-1\right)x^{\whn}_{1i}\left(-1\right)v_{\Lambda_l}=0
\eeq
for $\underline{2} \leq  i,j  \leq \underline{l}$ or $i=j=0$, and
\beq\label{i01}
x^{\whn}_{1\underline{i}}\left(-1\right)x^{\whn}_{10}\left(-1\right)v_{\Lambda_l}=0
\eeq
for $i=2, \ldots, l$. 

We will say that monomial vector $x(\pi)v_{\Lambda_l}$ satisfies initial conditions for $W_{FS}(\Lambda_l)$ if it does not contain factors $x^{\whn}_{1\underline{0}}\left(-\frac{1}{2}\right)$, $x^{\whn}_{1i}(-1)$ for $i=2, \ldots, l$, $x^{\whn}_{1j}\left(-1\right)x^{\whn}_{1i}\left(-1\right)$ for $\underline{2} \leq  i, j  \leq \underline{l}$ and $i=j=0$ or $x^{\whn}_{1\underline{i}}\left(-1\right)x^{\whn}_{10}\left(-1\right)$ for $i=2, \ldots, l$. 
From the definition of vertex operator \ref{vo1} also follows that
\beq\label{i04}
x^{\whn}_{1\underline{0}}\left(-\frac{1}{2}\right)x^{\whn}_{1\underline{0}}\left(-\frac{1}{2}\right)v_{\Lambda_0}=0,
\eeq
\beq\label{i4}
x^{\whn}_{1i}(-1)x^{\whn}_{1\underline{0}}\left(-\frac{1}{2}\right)v_{\Lambda_0}=0,
\eeq
for $i=2, \ldots, l, 0, \underline{2}, \ldots, \underline{l}$, 
\begin{eqnarray}\label{i3}
x^{\whn}_{1\underline{i}}(-1)x^{\whn}_{1i}(-1)v_{\Lambda_0}&=&Cx^{\whn}_{1\underline{j}}(-1)x^{\whn}_{1j}(-1)v_{\Lambda_0}=\\
\nonumber
&=&C'x^{\whn}_{10}(-1)x^{\whn}_{10}(-1)v_{\Lambda_0}=\\
\nonumber
&=&C''x^{\whn}_{1\underline{0}}\left(-\frac{3}{2}\right)x^{\whn}_{1\underline{0}}\left(-\frac{1}{2}\right)v_{\Lambda_0}, 
\end{eqnarray}
for $i,j=2, \ldots, l$, $i \neq j$ and
\beq\label{i5}
x^{\whn}_{1i}(-1)x^{\whn}_{1j}(-1)x^{\whn}_{1t}(-1)v_{\Lambda_0}=0,
\eeq
for $i,j,t =2, \ldots, l, 0, \underline{2}, \ldots, \underline{l}$. 

We will say that monomial vector $x(\pi)v_{\Lambda_0}$ satisfies initial conditions for $W_{FS}(\Lambda_0)$ if it does not contain factors $x^{\whn}_{1\underline{0}}\left(-\frac{1}{2}\right)x^{\whn}_{1\underline{0}}\left(-\frac{1}{2}\right)$, $x^{\whn}_{1i}\left(-1\right)x^{\whn}_{1\underline{0}}\left(-\frac{1}{2}\right)$ or  $x^{\whn}_{1t}(-1)x^{\whn}_{1i}(-1)$, when $i,t=2, \ldots, l, 0, \underline{2}, \ldots, \underline{l}$.

From the discussion from above now follows
\begin{prop}\label{p1}
The set of monomial vectors $x(\pi)v_{\Lambda_i}$ satisfying initial conditions and difference conditions (\ref{ur}) span $W_{FS}(\Lambda_i)$, for $i=0,l$.
\end{prop}

\subsection{Coefficients of level one intertwining operators.}
In the proof of linear independence of the spanning set we will use coefficients of intertwining operators among twisted $V_Q$-modules, (cf. \cite{DLM},  \cite{X95}, see also \cite{DL96}).

On the top of the level one standard module $L(\Lambda_l)$ is the spin module $L(\pi_0\lambda_l)$ of dimension $2^l$, spanned with weight vectors $v_{{\scriptstyle\sum}}$ of weights $\gamma_{\underline{j}}=\frac{1}{2}\left(\sum_{i \in {\scriptstyle\sum}} v_i-\sum_{j \notin {\scriptstyle\sum}}v_j\right)$, where ${\scriptstyle\sum} \subset \{1, \ldots, l\}$, (cf. \cite{Car}, \cite{H}). We will consider weights $\gamma_{\underline{j}}$ for which $1 \in {\scriptstyle\sum}$. Denote by $\gamma'_{\underline{j}}$ weights obtained from $\gamma_{\underline{j}}$ by diverting all the signs of $v_i$. 

We define $V_Q^{T, \lambda_1}$ and $L(\Lambda_l)^{\lambda_1}$, irreducible representations of twisted affine Lie algebra $\wtg[\whn_{\lambda_1}]$ (cf. \cite{L85}). By the result of \cite{Li}, follows that $(V^{\lambda_1}, Y^{\whn, \lambda_1})=(V, Y(\Delta(\lambda_1,z)\cdot, z))$, where $V=V_Q^{T}$ or $V=L(\Lambda_l)$ and where
\beqn
\Delta(\lambda_1,z)=z^{\lambda_1 (0)}\text{exp}\left(\sum_{n=1}^{\infty}\frac{\lambda_1(n)}{-n}(-z)^{-n}\right),
\eeqn
are $\nu_{\lambda_1}\nu$-twisted $V_Q$-modules respectively.

Denote by $\left[\lambda_1\right]$ the identity map on the vector space $V$ endowed with two different structures of level one irreducible $\wtg[\whn]$-modules. By the construction of these modules follows that for any root $\alpha$, $m \in \frac{1}{2}\mathbb{Z}$ we have
\begin{gather}\label{int1}
	x^{\whn}_{\alpha}(m)\left[\lambda_1\right] = \left[\lambda_1\right]x^{\whn}_{\alpha} ( m+ \langle\lambda_1, \alpha_{(0)}\rangle ),
\end{gather}
(cf. \cite{DLM,Li}).

In the proof of linear independence we will use coefficients of the intertwining operator $I(\cdot, z)$ of type $\displaystyle\binom{V_Q^{T, \lambda_1} }{V_Q^{ \lambda_1}   \,\,  V_Q^{T}}$ (see Proposition 2.7 in \cite{DLM}). 
Denote by $A_{\lambda_1}$ the coefficient of $(-z)^{0}$ in $I(\left[\lambda_1\right]\mathbbm{1}, z)$. For the suitably normalized highest weight vector $v_{\Lambda_0}$ we have 
\beq \label{A1}A_{\lambda_1}v_{\Lambda_0}=\left[\lambda_1\right] v_{\Lambda_0}.
\eeq From the commutator formula (cf. formula (2.9) of \cite{DLM}) follows that $A_{\lambda_1}$ commutes with the twisted vertex operators $x_{\alpha}^{\whn}(z)$ for $\alpha \in \Gamma_1$.

Using the same arguments as Primc in \cite{P13}
, we can prove the following lemmas.
\begin{lem}\label{lem10}
	For $j=2, \ldots, l$ we have
		$$\left[\lambda_1\right] v_{\Lambda_0}=C_0 x_{1\underline{0}}^{\whn}(-\frac{1}{2})v_{\Lambda_0},$$
where $C_0 \in \mathbb{C}\setminus \{0\}$.
\end{lem}
\begin{proof}
	We will show that $\left[\lambda_1\right]^{-1}x_{1\underline{0}}^{\whn}(-\frac{1}{2})v_{\Lambda_0}$ is a highest weight vector of $V_Q^T$. From
	\beqn
	\alpha^{\vee}(0)\left[\lambda_1\right]^{-1}x_{1\underline{0}}^{\whn}(-\frac{1}{2})v_{\Lambda_0}=\left[\lambda_1\right]^{-1}(\alpha^{\vee}(0)-\left\langle \alpha, \lambda_1\right\rangle c )x_{1\underline{0}}^{\whn}(-\frac{1}{2})v_{\Lambda_0}=0,
	\eeqn
		for $\alpha^{\vee} \in \mathfrak{h}_{(0)}$, follows that $\left[\lambda_1\right]^{-1}x_{1\underline{0}}^{\whn}(-\frac{1}{2})v_{\Lambda_0}$ is a weight vector with weight $\Lambda_0$. From
	\begin{align}\nonumber
	x_{\underline{1}0}(\frac{1}{2})\left[\lambda_1\right]^{-1}x_{1\underline{0}}^{\whn}(-\frac{1}{2})v_{\Lambda_0}&=\left[\lambda_1\right]^{-1}x_{\underline{1}0}(\frac{3}{2})x_{1\underline{0}}^{\whn}(-\frac{1}{2})v_{\Lambda_0}=0,&\\
\nonumber
	x_{1\underline{2}}(0)\left[\lambda_1\right]^{-1}x_{1\underline{0}}^{\whn}(-\frac{1}{2})v_{\Lambda_0}&=\left[\lambda_1\right]^{-1}x_{1\underline{2}}(-1)x_{1\underline{0}}^{\whn}(-\frac{1}{2})v_{\Lambda_0}=0,&\\
	\nonumber
	x_{j\underline{j+1}}(0)\left[\lambda_1\right]^{-1}x_{1\underline{0}}^{\whn}(-\frac{1}{2})v_{\Lambda_0}&=\left[\lambda_1\right]^{-1}x_{j\underline{j+1}}(0)x_{1\underline{0}}^{\whn}(-\frac{1}{2})v_{\Lambda_0}=0,&
	\end{align}
	for $j \neq 1$, follows that $\left[\lambda_1\right]^{-1}x_{1\underline{0}}^{\whn}(-\frac{1}{2})v_{\Lambda_0}$ is a highest weight vector.
    \end{proof}
\begin{lem}\label{lem1}
For $j=2, \ldots, l$ and with properly normalized $\left[\lambda_1\right]$, $x_{1j}^{\whn}$ and vector $v_{\underline{j}}$ of weight $\displaystyle\frac{1}{2}\left(\sum_{\substack{1\leq t\leq l\\ t \neq j}}v_t-v_j\right)$ we have
\begin{itemize}		\item[a)] \label{int2}
		$\left[\lambda_1\right] v_{\Lambda_l}=C_0 x_{10}^{\whn}(-1)v_{\Lambda_l}=C_0'x_{1j}^{\whn}(-1)v_{\underline{j}},$
        \item[b)] $\left[\lambda_1\right] v_{\underline{j}}=C x_{1\underline{j}}^{\whn}(-1) v_{\Lambda_l},$
        \end{itemize}
        where $C_0,C_0',C \in \mathbb{C}\setminus \{0\}$.
\end{lem}
\begin{proof}
In a similar way as in Lemma \ref{lem10}  we can show that $\left[\lambda_1\right]^{-1}x_{10}^{\whn}(-1)v_{\Lambda_l}$ is a highest weight vector of weight $\Lambda_l$. The second equality in the statement a) follows from the first equality and
	\beqn
	0=x_{\underline{j}0}(0) 0=x_{\underline{j}0}(0) x_{1j}(-1)v_{\Lambda_l}=Cx_{10}^{\whn}(-1)v_{\Lambda_l}+C'x_{1j}(-1)v_{\underline{j}}.
	\eeqn
	Now using statement a) and
	\beqn
	\left[\lambda_1\right] v_{\underline{j}}=\left[\lambda_1\right]x_{\underline{j}0}(0)v_{\Lambda_l}=x_{\underline{j}0}(0)x_{1j}(-1)v_{\underline{j}}=x_{10}^{\whn}(-1)v_{\underline{j}}
	\eeqn
	follows the statement b).
\end{proof}
Fix $\sum=\{1, \ldots, p\} \subset \{1, \ldots, l\}$. From previous lemma, by induction on $p$, follows
\begin{lem}\label{lem11} With properly normalized $\left[\lambda_1\right]$, $x_{1j}^{\whn}$ and vector $v_{\scriptstyle\sum}$ of weight $\displaystyle\frac{1}{2}\left(\sum_{i \in {\scriptstyle\sum}} v_i-\sum_{j \notin {\scriptstyle\sum}}v_j\right)$, we have 
\begin{itemize}
    \item[a)] $\left[\lambda_1\right]v_{\scriptstyle\sum'}=Cx^{\whn}_{1\underline{j}}(-1)v_{\scriptstyle\sum}$, where $\sum=\sum'\cup \{j\}$ and $C \in \mathbb{C}\setminus \{0\}$,
     \item[b)] $\left[\lambda_1\right]v_{\scriptstyle\sum}=C_0x^{\whn}_{1j}(-1)v_{\scriptstyle\sum'}$, where $\sum=\sum'\cup \{j\}$ and $C_0 \in \mathbb{C}\setminus \{0\}$.
\end{itemize}
\end{lem}

In the same way as in Lemma 6.1 from \cite{P13} we can prove the following lemma: 
\begin{lem}\label{lem2}[cf.\cite{P13}]
	Let $I$ be an intertwining operator of type $\displaystyle\binom{M_3}{M_1   \,\,  M_2}$, where $M_i$, $i=1,2,3$ are  irreducible twisted modules for vertex operator algebra $V_Q$, let $M$ be the top of $M_1$ and $v$ a vector on the top of $M_2$. Then there is $a \in \mathbb{Q}$ such that the top of $M_3$ is a $\mathfrak{g}_{(0)}$-module
	$$U(\mathfrak{g}_{(0)})\left\{w_av : w \in M\right\}.$$
\end{lem}
By using the Lemma \ref{lem2}, we can prove
\begin{lem}\label{lem3}
Let $j \in \{1, \ldots , l\}$ be fixed. For properly normalized scalar  $a \in \mathbb{C}\setminus\{0\}$: 
\begin{itemize}
\item[a)] there is a coefficient $A_{\underline{j}}: V_Q^{T} \rightarrow L(\Lambda_l)$ of an intertwining operator $I(a v_{\underline{j}},z)$ of type $\displaystyle\binom{L(\Lambda_l) }{V_Q^{ \pi_0\lambda_l}   \,\,  V_Q^{T}}$, which commutes with the action of $\mathfrak{g}_{1}[\whn]$ such that 
\beq\label{lem31}
A_{\underline{j}}(v_{\Lambda_0})= v_{\underline{j}},
\eeq
\item[b)] there is a coefficient $A_{\underline{j}'}: L(\Lambda_l) \rightarrow V_Q^{T}$ of an intertwining operator $I(a v_{\underline{j}'},z)$ of type $\displaystyle\binom{ V_Q^{T}}{V_Q^{ \pi_0\lambda_l}   \,\, L(\Lambda_l)}$, which commutes with the action of $\mathfrak{g}_{1}[\whn]$ such that 
\begin{eqnarray}\label{lem32}
A_{\underline{j}'}(v_{\underline{j}})&=& v_{\Lambda_0},\\
\label{lem321}
A_{\underline{j}'}(v_{t})&=&0, \ \ \ \ \text{for} \ \ t \neq j.
\end{eqnarray}
\end{itemize} 
\end{lem}
\begin{proof}
The existence of the intertwining operator $I(\cdot, z)$ of the type $\displaystyle\binom{L(\Lambda_l) }{V_Q^{ \pi_0\lambda_l}   \,\,  V_Q^{T}}$ follows as in the beginning of this section, (cf. \cite{DLM}, see also \cite{BK23}). Let $v_{\Lambda_0}$ be a vector on the top of ${V}_Q^{T}$. By Lemma \ref{lem2} there is a properly normalized vector $v_{\underline{j}}$ on the top of $V_Q^{\pi_0\lambda_l}$ and an $m \in \mathbb{Q}$ such that ${(v_{\underline{j}})}_mv_{\Lambda_0}$ is proportional to $v_{\underline{j}}$. Let $A_{\underline{j}}$ denotes the corresponding coefficient of an intertwining operator $I(a v_{\underline{j}},z)$. Then (\ref{lem31}) in the statement a) follows.

From the theorem 4.4 in \cite{X95} follows the existence of the intertwining operator $I(\cdot, z)$ of the type $\displaystyle\binom{ V_Q^{T '}}{V_Q^{ \pi_0\lambda_l}   \,\, L(\Lambda_l)'}$, where $V_Q^{T '}$ and $L(\Lambda_l)'$ denote the contragredient twisted $V_Q$-modules. From Proposition 4.3.  \cite{X95} follows that $V_Q^{T '}$ and $L(\Lambda_l)'$ are isomorphic to $V_Q^{T}$ and $L(\Lambda_l)$, respectively. Let $v_{\underline{j}}$ be a vector on the top of $L(\Lambda_l)$. By Lemma \ref{lem2} there is a properly normalized vector $v_{\underline{j}'}$ on the top of $V_Q^{\pi_0\lambda_l}$ and an $m \in \mathbb{Q}$ such that ${(v_{\underline{j}'})}_mv_{\underline{j}}$ is proportional to $v_{\Lambda_0}$. Let $A_{\underline{j}'}$ denotes the corresponding coefficient of an intertwining operator $I(a v_{\underline{j}'},z)$. Now, (\ref{lem32}) and (\ref{lem321}) in the statement b) follow.

From the (generalized) Jacobi identity for intertwining operators follows that coefficients in both cases commute with the action of $\mathfrak{g}_{1}[\whn]$.
\end{proof}

\begin{rem}\label{rem1}
We will use Lemma \ref{lem1} and Lemma \ref{lem3} in the proof of linear independence in the following ways: 
\begin{itemize}
	\item[1)] By using the coefficient $A_{\underline{j}}$ of intertwining operator as in the statement a) of Lemma \ref{lem3}, we map monomial vector $x^{\whn}_{1\underline{j}}(-1)v_{\Lambda_0}$ to monomial vector $x^{\whn}_{1\underline{j}}(-1)v_{\Lambda_l}$. From the statement b) of Lemma \ref{lem1} follows that  $$x^{\whn}_{1\underline{j}}(-1)v_{\Lambda_l}=[\lambda_1]v_{\underline{j}}.$$
	By acting with the coefficient $A_{\underline{j}'}$ of intertwining operator as in the part b) of Lemma \ref{lem3} we get
$$A_{\underline{j}'}[\lambda_1]v_{\underline{j}}=[\lambda_1]v_{\Lambda_0}.$$
\item[2)] For $t<j$, we have
$$A_{\underline{j}'}A_{\underline{j}}x^{\whn}_{1\underline{t}}(-1)v_{\Lambda_0}=A_{\underline{j}'}[\lambda_1]v_{\underline{t}}=0.$$
From this follows that for each $j$, composition $A_{\underline{j}'}A_{\underline{j}}$ maps monomial vector $x^{\whn}_{1\underline{t}}(-1)v_{\Lambda_0}$, such that $x^{\whn}_{1\underline{t}}(-1)>x^{\whn}_{1\underline{j}}(-1)$, into zero vector.
\end{itemize}\end{rem}

\begin{rem}\label{rem2} Similarly as in Remark \ref{rem1}, in the proof of linear independence, we will need also:
\begin{itemize}
	\item[1)] By using the coefficient $A_{j}$ of intertwining operator as in the part a) of Lemma \ref{lem3}, we map monomial vector $x^{\whn}_{1j}(-1)v_{\Lambda_0}$ to monomial vector $x^{\whn}_{1j}(-1)v_{\underline{j}}$. From the statement a) of Lemma \ref{lem1} 
and by using the coefficient $A_{\underline{j}'}$ of intertwining operator as in the Remark \ref{rem1} follows 
$$A_{l'}[\lambda_1]v_{\Lambda_l}=[\lambda_1]v_{\Lambda_0}.$$
\item[2)] For $t>j$, we also have
$$A_{l'}A_{j}x^{\whn}_{1t}(-1)v_{\Lambda_0}=A_{l'}x^{\whn}_{1t}(-1)v_{\underline{j}}=0.$$
\end{itemize}\end{rem}

Following the approach of \cite{B}, we will call monomial of the form $x^{\whn}_{1j_{p+1}}(-m-p)\cdots x^{\whn}_{1j_2}(-m-1)x^{\whn}_{1j_1}(-m)$ a successive block. By using previous Lemmas as in Remarks \ref{rem1} and \ref{rem2}, we will describe the action of coefficients of intertwining operators on successive blocks.
\begin{lem}\label{lem7} Let $x^{\whn}(\pi)=x^{\whn}(\pi_2)x^{\whn}(\pi_1)=x^{\whn}(\pi_2) x^{\whn}_{1j_{p+1}}(-m-p)\cdots x^{\whn}_{1j_2}(-m-1)x^{\whn}_{1j_1}(-m)$ an element from the spanning set of $W_{FS}(\Lambda)$, for some level 1 standard module  with highest weight $\Lambda$, where $p \in \mathbb{N}$ is maximal so that $x^{\whn}(\pi_1)$ is successive block, and where $m = \frac{1}{2}$ if $j=\underline{0}$ and $i=0$, $m =1$ if $j=0, \underline{2}, \ldots, \underline{l}$, $m =1$ if $j=2, \ldots, l$ and $i=0$, $m= 2$ if  $j=2, \ldots, l$ and $i=l$ and $i=0$ or $m= \frac{3}{2}$ if $j=\underline{0}$ and $i=l$. There exists an intertwining operator $I$, which commutes with the action of $\mathfrak{g}_{1}[\whn]$ so that the following holds:
\begin{itemize}
\item[a)] $Ix^{\whn}(\pi_1)v_{\Lambda_i}=C[\lambda_1]^{p}v_{\Lambda_i'}$, where $C \in \mathbb{C} \setminus\{0\}$ and $v_{\Lambda_i'}$ is a highest weight vector of level $1$,
\item[b)] $Ix^{\whn}(\pi_1')v_{\Lambda_i}=0$, where $x^{\whn}(\pi_1')> x^{\whn}(\pi_1)$,
\item[c)] $Ix^{\whn}(\pi)v_{\Lambda_i}=C[\lambda_1]^{p}x^{\whn}(\pi_2)^{+p}v_{\Lambda_i'}$, where $C \in \mathbb{C} \setminus\{0\}$, $x^{\whn}(\pi_2)^{+p}>x^{\whn}(\pi_2)$ satisfies initial and difference conditions on standard module $L(\Lambda_i')$ of level $1$.
\end{itemize}
	\end{lem}
\begin{proof}
We prove the part a) by considering every possible case. We start with the case when  $x^{\whn}(\pi)v_{\Lambda_0}=x^{\whn}(\pi_2)x^{\whn}(\pi_1)x_{1\underline{0}}\left(-\frac{2p-1}{2}\right)\cdots x_{1\underline{0}}\left(-\frac{3}{2}\right)x_{1\underline{0}}\left(-\frac{1}{2}\right)v_{\Lambda_0}$. From Lemma \ref{lem10}, follows 
\beq\label{lnz50}
x^{\whn}(\pi)v_{\Lambda_0}=[\lambda_1]^{p}x^{\whn}(\pi_2)^{+p}v_{\Lambda_0},
\eeq
Using Lemma \ref{lem1} a) analogously follow
\beq\label{lnz50}
x^{\whn}(\pi)v_{\Lambda_l}=x^{\whn}(\pi_2)x^{\whn}_{10}(-p)\cdots x_{10}(-1)v_{\Lambda_l}=[\lambda_1]^{p}x^{\whn}(\pi_2)^{+p}v_{\Lambda_l}.
\eeq 
If $x^{\whn}(\pi)v_{\Lambda_0}=x^{\whn}(\pi_2)x^{\whn}_{1\underline{j_p}}(-p)\cdots x^{\whn}_{1\underline{j_1}}(-1)v_{\Lambda_0}$, $j_1=2, 3, \ldots, l, \underline{0}$, from Lemma \ref{lem3} a) we have a coefficient $A_{\scriptsize\sum}$ of an intertwining operator of type $\displaystyle\binom{L(\Lambda_l) }{V_Q^{ \pi_0\lambda_l}   \,\,  V_Q^{T}}$, which commutes with the action of $\mathfrak{g}_{1}[\whn]$ and such that maps monomial vector $x^{\whn}(\pi) v_{\Lambda_0}$ into
\beq\label{lnz5}
A_{\scriptsize\sum}x^{\whn}(\pi)v_{\Lambda_0}=x^{\whn}(\pi_2)x^{\whn}_{1\underline{j_p}}(-p)\cdots  x^{\whn}_{1\underline{j_1}}(-1)v_{\scriptsize\sum},
\eeq 
where $v_{\scriptsize\sum}$ is a weight vector of weight $\frac{1}{2}\left(\sum_{i \in {\scriptstyle\sum}} v_i-\sum_{j \notin {\scriptstyle\sum}}v_j\right)$, such that $j_1, \ldots, j_p \in \sum$. Using Lemma \ref{lem11} a) now follows
\beq\label{lnz511}
A_{\scriptsize\sum}x^{\whn}(\pi)v_{\Lambda_0}=[\lambda_1]^{p}x^{\whn}(\pi_2)^{+p}v_{\scriptsize\sum'},
\eeq 
where $\sum=\sum' \cup \{j_1, \ldots, j_p\}$. On (\ref{lnz511}) we act with $A_{\scriptsize\sum'}$, a coefficient of an intertwining operator of type $\displaystyle\binom{V_Q^{T} }{V_Q^{ \pi_0\lambda_l}   \,\,  L(\Lambda_l)}$, which commutes with the action of $\mathfrak{g}_{1}[\whn]$ (see Lemma \ref{lem3} b) or Remark \ref{rem2}), and maps (\ref{lnz511}) into 
\beq\label{lnz512}
A_{\scriptsize\sum'}[\lambda_1]^{p}x^{\whn}(\pi_2)^{+p}v_{\scriptsize\sum'}=[\lambda_1]^{p}x^{\whn}(\pi_2)^{+p}v_{\Lambda_0}.
\eeq  
Using part b) of Lemma \ref{lem1} and part a) of Lemma \ref{lem11}, cases when  $x^{\whn}(\pi_1)v_{\Lambda_l}=x^{\whn}_{1\underline{j_p}}(-p)\cdots $ $x^{\whn}_{1\underline{j_1}}(-1)v_{\Lambda_l}$ and when $j=2, \ldots, l$, are considered in a similar way.

On monomials of the form $x^{\whn}(\pi)v_{\Lambda_0}=x^{\whn}(\pi_2)x^{\whn}_{1{j_p}}(-p)\cdots x^{\whn}_{1{j_1}}(-1)v_{\Lambda_0}$, for $j=2, \ldots, l$, we act with the coefficient $A_{\scriptsize\sum'}$ of the intertwining operators of type $\displaystyle\binom{L(\Lambda_l) }{V_Q^{ \pi_0\lambda_l}  \,\,  V_Q^{T}}$, which commutes with factors of $x^{\whn}(\pi)$ and maps $v_{\Lambda_0}$ to a weight vector $ v_{\scriptsize\sum'}$ of weight $\frac{1}{2}\left(\sum_{i \in {\scriptstyle\sum}} v_i-\right. $ $\left. -\sum_{j \notin {\scriptstyle\sum}}v_j\right)$, such that $j_1, \ldots, j_p \notin \sum'$. Using Lemma \ref{lem11} b) now follows
\beq\label{lnz513}
A_{\scriptsize\sum'}x^{\whn}(\pi)v_{\Lambda_0}=[\lambda_1]^{p}x^{\whn}(\pi_2)^{+p}v_{\scriptsize\sum},
\eeq 
where $\sum=\sum' \cup \{j_1, \ldots, j_p\}$. On (\ref{lnz513}) we act with $A_{\scriptsize\sum'}$, a coefficient of an intertwining operator of type $\displaystyle\binom{V_Q^{T} }{V_Q^{ \pi_0\lambda_l}   \,\,  L(\Lambda_l)}$, which commutes with the action of $\mathfrak{g}_{1}[\whn]$ (see Lemma \ref{lem3} b)), and maps (\ref{lnz513}) into 
\beq\label{lnz514}
A_{\scriptsize\sum'}[\lambda_1]^{p}x^{\whn}(\pi_2)^{+p}v_{\scriptsize\sum}=[\lambda_1]^{p}x^{\whn}(\pi_2)^{+p}v_{\Lambda_0}.
\eeq  
By using composition of coefficients of intertwining operators from Lemma \ref{lem3} b) and  $A_{\lambda_1}$ of intertwining operator $\displaystyle\binom{V_Q^{T, \lambda_1} }{V_Q^{ \lambda_1}   \,\,  V_Q^{T}}$ that commutes with $x^{\whn}(\pi)$, cases when $x^{\whn}(\pi_1)v_{\Lambda_l}$ are of the form $x^{\whn}(\pi_1)= x^{\whn}_{1{j_p}}(-p)\cdots x^{\whn}_{1{j_1}}(-2)$, for $j_1=2, \ldots, l$, or of the form $x^{\whn}(\pi)=x^{\whn}_{1\underline{0}}(-\frac{2p-1}{2})\cdots x^{\whn}_{1\underline{0}}(-\frac{3}{2})$ are solved similarly as previous case.

The proof of part b) follows directly from Remarks \ref{rem1} and \ref{rem2}. In each case analyzed in the proof of part a), we got monomials $x^{\whn}(\pi_2)^{+p}$ in which the degree of each factor is lifted by $p$. From the definition of difference and initial conditions for level one, follows that $x^{\whn}(\pi_2)^{+p}$ are in the spanning set of $W_{FS}(\Lambda_i)$.
\end{proof}
\subsection{Proof of linear independence}
The main result of this part is the proof of the following theorem.

\begin{thm}\label{t1}
The set of monomial vectors $x(\pi)v_{\Lambda_i}$ satisfying initial and difference conditions is a basis of $W_{FS}(\Lambda_i)$, for $i=0,l$.
\end{thm}
\begin{proof}
From Proposition \ref{p1} we know that the set of monomial vectors $x(\pi)v_{\Lambda_i}$ satisfying initial and difference conditions is a spanning set of $W_{FS}(\Lambda_i)$.

We will assume that we have
	\beq\label{lnz1}
	\sum c_{\pi'}^{\whn}x^{\whn}(\pi')v_{\Lambda_i}=0,
	\eeq
where all monomials $x^{\whn}(\pi')$ satisfy initial and difference conditions for $W_{FS}(\Lambda_i)$. We will also assume that all monomials are of degree greater than $-n$ and that coefficients of $x^{\whn}(\pi')$  in (\ref{lnz1}) are zero for all $x^{\whn}(\pi')<x^{\whn}(\pi)$, where $x^{\whn}(\pi)$ is some fixed monomial in (\ref{lnz1}). We shall prove the linear independence by induction on degree and order of monomials simultaneously for level one standard modules.
	
To show that $c_{\pi'}=0$, we will first assume that $x^{\whn}(\pi)=\cdots x^{\whn}_{1j}(-m)$, where $m \geq 2$ if $j=0, \underline{2}, \ldots, \underline{l}$, $m \geq 2$ if $j=2, \ldots, l$ and $i=0$, $m\geq 3$ if  $j=2, \ldots, l$ and $i=l$, $m \geq \frac{3}{2}$ if $j=\underline{0}$ and $i=0$ or $m\geq \frac{5}{2}$ if $j=\underline{0}$ and $i=l$.
	
On the smallest monomial vectors with respect to the monomial order in (\ref{lnz1}) we act with the coefficient $A_{\lambda_1}$ of intertwining operator $\displaystyle\binom{V_Q^{T, \lambda_1} }{V_Q^{ \lambda_1}   \,\,  V_Q^{T}}$ (respectively $\displaystyle\binom{L(\Lambda_l)^{\lambda_1}}{V_Q^{ \lambda_1}   \,\,  L(\Lambda_l)}$) that commutes with $x^{\whn}(\pi)$ and maps $v_{\Lambda_0}$ to $C \cdot [\lambda_1]v_{\Lambda_0}$, ($v_{\Lambda_l}$ to $C \cdot[\lambda_1]v_{\Lambda_l}$, respectively). In all these cases from (\ref{lnz1}) we get
	\beq\label{lnz2}
	\sum c_{\pi'}^{\whn}x^{\whn}(\pi')C \cdot [\lambda_1]v_{\Lambda_i}=0.
	\eeq
Bijection $[\lambda_1]$ commutes to the left with monomials and lifts the degree of each factor by one, i.e. after dropping operator $[\lambda_1]$ we get
	\beq\label{nz3}
	\sum c_{\pi'}^{\whn}{x^{\whn}(\pi')}^{+1}v_{\Lambda_i}=0,
	\eeq
where all monomials ${x^{\whn}(\pi')}^{+1}$ satisfy difference and initial conditions for $k=1$. By the induction presumption follows that $c_{\pi'}^{\whn}=0$.

Next we will consider cases when monomial vector $x^{\whn}(\pi)v_{\Lambda_i}$ in (\ref{lnz1}) is of the form $x^{\whn}(\pi_2)x^{\whn}(\pi_1)=x^{\whn}(\pi_2)\cdots x_{1j}\left(-m\right)v_{\Lambda_i}$, where $x^{\whn}(\pi_2), x^{\whn}(\pi_1)$ are  monomials from the spanning set and  where $m =1$ if $j=0, \underline{2}, \ldots, \underline{l}$, $m =1$ if $j=2, \ldots, l$ and $i=0$, $m= 2$ if  $j=2, \ldots, l$ and $i=l$, $m = \frac{1}{2}$ if $j=\underline{0}$ and $i=0$ or $m= \frac{3}{2}$ if $j=\underline{0}$ and $i=l$.

By action of operator $I$ from Lemma \ref{lem7} from (\ref{lnz1}) follows
	\beq\label{lnz7}
I\left(\sum c_{\pi'}^{\whn}x^{\whn}(\pi'_2)x^{\whn}(\pi'_1)v_{\Lambda_i}\right)=I\left(\sum_{x^{\whn}(\pi'_1)=x^{\whn}(\pi_1)} c_{\pi'}^{\whn}x^{\whn}(\pi'_2)x^{\whn}(\pi'_1)v_{\Lambda_i}\right)=0,
\eeq
since by induction presumption $I\left(\sum_{x^{\whn}(\pi'_1)<x^{\whn}(\pi_1)} c_{\pi'}^{\whn}x^{\whn}(\pi'_2)x^{\whn}(\pi'_1)v_{\Lambda_i}\right)=0$ and by part b) Lemma \ref{lem7} $I\left(\sum_{x^{\whn}(\pi'_1)>x^{\whn}(\pi_1)} c_{\pi'}^{\whn}x^{\whn}(\pi'_2)x^{\whn}(\pi'_1)v_{\Lambda_i}\right)=0$. From parts a) and c) of Lemma \ref{lem7} from (\ref{lnz7}) follows
	\beq\label{lnz71}
C[\lambda_1]^{p}\sum_{x^{\whn}(\pi'_1)=x^{\whn}(\pi_1)} c_{\pi'}^{\whn}x^{\whn}(\pi'_2)^{+p}v_{\Lambda'}=0.
\eeq
After dropping $[\lambda_1]^{p}$ from (\ref{lnz71}) follows
	\beq\label{lnz72}
\sum_{x^{\whn}(\pi'_1)=x^{\whn}(\pi_1)} c_{\pi'}^{\whn}x^{\whn}(\pi'_2)^{+p}v_{\Lambda'}=0,
\eeq
where $v_{\Lambda'}$ is a highest weight vector of level one standard module, and $x^{\whn}(\pi'_2)^{+p}$ are monomials of degree greater or equal to $-n+1$ from the spanning set of $W_{FS}(\Lambda')$. Now follows that $c_{\pi'}^{\whn}=0$. 
\end{proof}

\section*{Acknowledgement}
\noindent I am very grateful to Slaven Kožić and Mirko Primc for helpful discussions during the preparation of this work.\\
This work has been partially supported by the Croatian Science Foundation under the project IP-2025-02-4720 and by the project ``Implementation of cutting-edge research and its application as part of the Scientific Center of Excellence for Quantum and Complex Systems, and Representations of Lie Algebras'', Grant No. PK.1.1.10.0004, co-financed by the European Union through the European Regional Development Fund - Competitiveness and Cohesion Programme 2021-2027. This work has been partially supported by the University of Rijeka project uniri-iskusni-prirod-23-66.

\linespread{1.0}

\end{document}